\documentclass[11pt,a4paper]{article}

\usepackage[margin=27mm]{geometry}
\usepackage{amsmath,amssymb,amsthm,mathtools,mathrsfs}
\usepackage{microtype}
\usepackage{needspace}
\usepackage[hidelinks,unicode]{hyperref}
\usepackage{aliascnt}
\usepackage[nameinlink,noabbrev]{cleveref}

\usepackage{indentfirst}
\usepackage{enumitem}

\makeatletter
\newcommand{\cfcite}[2][]{%
  \begingroup
  \let\ln@saved@cite\@cite
  \def\@cite##1##2{\ln@saved@cite{cf.~##1}{##2}}%
  \if\relax\detokenize{#1}\relax
    \cite{#2}%
  \else
    \cite[#1]{#2}%
  \fi
  \endgroup
}
\makeatother

\allowdisplaybreaks[2]

\theoremstyle{plain}
\newtheorem{theorem}{Theorem}[section]
\newaliascnt{lemma}{theorem}
\newtheorem{lemma}[lemma]{Lemma}
\aliascntresetthe{lemma}
\newaliascnt{proposition}{theorem}
\newtheorem{proposition}[proposition]{Proposition}
\aliascntresetthe{proposition}
\newaliascnt{corollary}{theorem}
\newtheorem{corollary}[corollary]{Corollary}
\aliascntresetthe{corollary}
\newaliascnt{maintheorem}{theorem}

\aliascntresetthe{maintheorem}
\theoremstyle{definition}
\newaliascnt{definition}{theorem}
\newtheorem{definition}[definition]{Definition}
\aliascntresetthe{definition}
\newaliascnt{example}{theorem}

\aliascntresetthe{example}
\theoremstyle{remark}
\newaliascnt{remark}{theorem}

\aliascntresetthe{remark}
\crefname{theorem}{Theorem}{Theorems}
\crefname{lemma}{Lemma}{Lemmas}
\crefname{proposition}{Proposition}{Propositions}
\crefname{corollary}{Corollary}{Corollaries}
\crefname{maintheorem}{Theorem}{Theorems}
\crefname{definition}{Definition}{Definitions}
\crefname{example}{Example}{Examples}
\crefname{remark}{Remark}{Remarks}
\newcommand{\R}{\mathbb R}
\newcommand{\N}{\mathbb N}
\newcommand{\Z}{\mathbb Z}
\newcommand{\Sph}{\mathbb S}
\DeclareMathOperator{\diam}{diam}
\DeclareMathOperator{\Lip}{Lip}
\DeclareMathOperator{\dist}{dist}
\DeclareMathOperator{\asdim}{asdim}
\title{Expanders with Uniform Lipschitz Extension Properties}
\author{Ryo Fukano}
\date{December 15, 2026}
\hypersetup{
  pdftitle={Expanders with Uniform Lipschitz Extension Properties},
  pdfauthor={Ryo Fukano}
}
\begin{document}
\maketitle
\begin{NoHyper}
\begingroup
\renewcommand{\thefootnote}{}
\endgroup
\end{NoHyper}
\begin{abstract}
We construct a sequence of $40$-regular expanders with girth tending to infinity that enjoys the uniform Lipschitz extension property for every nonempty compact connected Lipschitz neighborhood retract in Euclidean space. 
Using this property, we show that the Higson corona of the coarse disjoint union \(W\) of their vertex sets has covering dimension one, whereas both the asymptotic dimension and the major coarse dimension of $W$ are infinite.
This answers a question of Dranishnikov negatively and questions of Yamauchi and of Brodskiy and Dydak affirmatively.
From the same sequence, we also construct a proper geodesic metric space and a countable compact metric space, each having infinite Nagata dimension and admitting every positive-dimensional sphere as a Lipschitz extensor.
This gives a negative answer to a question of Brodskiy, Dydak, Higes, and Mitra.
\end{abstract}

\section{Introduction}

We construct a sequence of $40$-regular expanders with girth tending to infinity and use this single sequence to resolve several problems in coarse geometry and Lipschitz extension theory.

We first consider the coarse disjoint union of the vertex sets of these graphs.
For an unbounded proper metric space $Z$, let $\nu Z$ denote its Higson corona.
Dranishnikov proved that if $\asdim Z<\infty$, then $\dim\nu Z=\asdim Z$, and asked whether this equality holds without the assumption of finite asymptotic dimension \cite[Theorem~6.2 and Problem~1]{Dr}.
Yamauchi showed that if $W$ is the coarse disjoint union of a sequence of finite connected graphs with girth tending to infinity, then every subspace $A\subset W$ satisfies $\asdim A\le1$ or $\asdim A=\infty$.
He also asked whether there exists such an example with $\dim\nu W<\infty$ in which the vertex degrees are uniformly bounded above and every vertex has degree at least three \cite[Theorem~1.3 and Question~1.4]{Ya}.
Our first main result is the following.

\begin{theorem}\label{corona}
There exist a sequence $(G_i)_{i\in\N}$ of $40$-regular expanders with girth tending to infinity and a coarse disjoint union $W$ of their vertex sets such that
\[
 \asdim W=\infty,\qquad \dim\nu W=1,\qquad
 \dim_{\rm COARSE}W=\infty.
\]
Here $\dim_{\rm COARSE}$ denotes the major coarse dimension.
\end{theorem}

Theorem~\ref{corona} answers Dranishnikov's question negatively and Yamauchi's question affirmatively.
Brodskiy and Dydak \cite[Section~10, Problems~1 and~2]{BD} asked whether a space of finite coarse dimension can have infinite asymptotic dimension and, separately, whether such a space can have infinite major coarse dimension.
Since $\dim_{\rm coarse}W=\dim\nu W=1$, the same space $W$ answers both questions affirmatively.

Our estimate for the dimension of the Higson corona rests on a uniform Lipschitz extension property.
A metric space $Y$ is a \emph{Lipschitz extensor} of $Z$ if every $Y$-valued Lipschitz map on a subset of $Z$ extends to all of $Z$ with at most a uniform multiplicative increase in its Lipschitz constant.
We write $e_Y(Z)$ for the optimal extension constant.
Throughout, spheres carry the chordal metric.

From the same sequence of graphs we construct a proper geodesic metric space $X$ of infinite Nagata dimension for which every positive-dimensional sphere is a Lipschitz extensor.
Brodskiy, Dydak, Higes, and Mitra proved that, under the assumption $\dim_N Z<\infty$, the sphere $\Sph^n$ is a Lipschitz extensor of $Z$ if and only if $\dim_N Z\le n$.
They asked whether one can drop the finite-dimensionality assumption from this characterization \cite[Theorem~4.1 and Problem~4.4]{BDHM}.
The space $X$ in Theorem~\ref{main} gives a counterexample for every $n\ge1$.
For $n=0$ the assumption is unnecessary \cite[Theorem~4.5]{BDHM}.

\begin{theorem}\label{main}
The sequence $(G_i)$ and the space $W$ in Theorem~\ref{corona} can be chosen together with a locally finite connected graph with unit edge lengths whose geometric realization $X$ satisfies the following properties.
\begin{enumerate}[label=\textup{(\arabic*)}]
\item Each $|G_i|$, realized with unit edge lengths, is an isometric subspace of $X$, and $W=\bigcup_i V(G_i)\subset X$ carries the induced metric.
\item $X$ is proper and geodesic, and $\dim_N X=\infty$.
\item For every integer $q\ge1$ and every nonempty compact connected Lipschitz neighborhood retract $Y\subset\R^q$,
\[
 \sup_i e_Y(V(G_i))\le\sup_i e_Y(|G_i|)\le e_Y(X)<\infty.
\]
\end{enumerate}
\end{theorem}

We construct $X$ by attaching each $|G_i|$ to the vertex $i^2$ of a ray at a chosen vertex of $G_i$.
We also construct a countable compact counterexample by rescaling the vertex sets of the $G_i$ so that their diameters tend to zero and identifying their chosen basepoints.

\begin{theorem}\label{compact-main}
For every nondecreasing function $P:[1,\infty)\to[1,\infty)$ satisfying $\lim_{s\to\infty}P(s)=\infty$, there exist a countable compact metric space $K_P$ with a unique accumulation point and $r_0\in(0,1]$ such that
\[
 \dim_N K_P=\infty,\qquad
 N_{K_P}(r)\le P(1/r)\quad(0<r\le r_0).
\]
Moreover, $e_Y(K_P)<\infty$ for every integer $q\ge1$ and every nonempty compact connected Lipschitz neighborhood retract $Y\subset\R^q$.
\end{theorem}

Thus a single countable compact space can give a counterexample for all $n\ge1$ while its covering numbers grow arbitrarily slowly.

\begin{corollary}\label{all-corona-dimensions}
For every integer $n\ge1$ there exists a proper metric space $W_n$ such that $\asdim W_n=\infty$ and $\dim\nu W_n=n$.
\end{corollary}

The construction of $W$ in Theorem~\ref{corona} also has a consequence for the coarse Baum--Connes conjecture.
By Willett and Yu \cite[Theorem~1.5]{WY}, the coarse assembly map for $W$ is injective but not surjective.
In particular, the coarse Baum--Connes conjecture can fail even for a bounded geometry metric space whose Higson corona has covering dimension one.

\section{Preliminaries}

\subsection{Metric spaces and Lipschitz extensions}

All metric spaces are assumed to be nonempty, and subsets carry the induced metric unless otherwise specified.
We write $\N=\{1,2,\ldots\}$, $\N_0=\N\cup\{0\}$, and $[m]=\{1,\ldots,m\}$ for $m\in\N$.
We write $\mathcal P(Z)$ for the power set of $Z$. We use natural logarithms and denote the Euclidean norm by $|\cdot|$.

In a metric space $Z$, we write $B(x,r)$ and $\overline B(x,r)$ for the open and closed balls of radius $r$ centered at $x$.
For $A,B\subset Z$, put $\dist(A,B)=\inf_{a\in A,b\in B}d(a,b)$, $d(x,A)=\dist(x,A)=\dist(\{x\},A)$, $N_r(A)=\{x:d(x,A)<r\}$, and $\diam A=\sup_{x,y\in A}d(x,y)$.
We add a subscript $Z$ when needed and take $\inf\varnothing=\infty$ and $\sup\varnothing=0$ for nonnegative quantities.
For $r>0$, an \emph{$r$-net} in $Z$ is a subset $D$ with $N_r(D)=Z$.

For $A\subset Z$ and $f:A\to Y$, write $\Lip f=\sup_{x,y\in A,\,x\ne y}d_Y(f(x),f(y))/d_Z(x,y)$, or $\Lip_{d_Z}f$ to specify the domain metric.
We call $f$ \emph{Lipschitz} if $\Lip f<\infty$ and \emph{$L$-Lipschitz} if $\Lip f\le L$.

\begin{definition}\label{def-extension-bound}
A number $E\ge1$ is a \emph{Lipschitz extension constant} for $(Z,Y)$ if, for every $A\subset Z$ and $L\ge0$, each $L$-Lipschitz map $f:A\to Y$ admits an $EL$-Lipschitz extension $F:Z\to Y$.
We denote the infimum of all such $E$ by $e_Y(Z)$ and call it the \emph{optimal extension constant}.
If $e_Y(Z)<\infty$, we say that $Y$ is a \emph{Lipschitz extensor} of $Z$.
\end{definition}
We regard the empty map as constant.
Since constant maps admit constant extensions, we may assume throughout the extension arguments that the given map is nonconstant.

Every $E>e_Y(Z)$ is an extension constant.
Restriction and rescaling give $e_Y(A)\le e_Y(Z)$ for every subspace $A\subset Z$ and $e_Y(Z,cd_Z)=e_Y(Z,d_Z)$ for $c>0$.
If $Y$ is complete, every $L$-Lipschitz map $f:A\to Y$ extends uniquely to an $L$-Lipschitz map on $\overline A$.

A path is a continuous map from a compact interval, and its length is the supremum of the sums of successive distances over all finite partitions of the interval.
A \emph{geodesic segment} from $x$ to $y$ is the image of an isometry from $[0,d(x,y)]$ onto a subset of $Z$ taking the endpoints to $x,y$.
A space is \emph{geodesic} if every pair of points is joined by such a segment.

\begin{definition}\label{def-geodesic-quasiconvex}
For $Q\ge1$, a metric space $Z$ is \emph{$Q$-quasiconvex} if any $x,y\in Z$ can be joined by a path of length at most $Qd(x,y)$.
Equivalently, by arc length parametrization, for every $s>0$ there is a path $\gamma:[0,s]\to Z$ from $x$ to $y$ with $\Lip\gamma\le Qd(x,y)/s$.
\end{definition}

\begin{definition}\label{def-metric-tree}
A \emph{metric tree} is a geodesic space in which the geodesic segment $[x,y]$ between any two points is unique and each geodesic triangle is a tripod.
That is, for any $x,y,z$ there exists $b$ such that $[x,y]=[x,b]\cup[b,y]$ and likewise for the other two sides, with the three segments from $b$ to $x,y,z$ intersecting pairwise only at $b$.
\end{definition}

\begin{definition}\label{def-wedge}
Given a nonempty index set $I$ and a family of pointed metric spaces $(Z_i,o_i)_{i\in I}$, let $W$ be the set obtained from the disjoint union $\bigsqcup_{i\in I}Z_i$ by identifying all basepoints $o_i$ with a single point $o$.
We regard each $Z_i$ as a subset of $W$ and define the metric by
\[
 d_W(x,y)=
 \begin{cases}
 d_{Z_i}(x,y),&x,y\in Z_i,\\
 d_{Z_i}(x,o_i)+d_{Z_j}(o_j,y),&x\in Z_i,\ y\in Z_j,\ i\ne j.
 \end{cases}
\]
We call this metric space the \emph{metric wedge} and denote it by $\bigvee_{i\in I}(Z_i,o_i)$.
Each inclusion $Z_i\hookrightarrow W$ is an isometric embedding.
\end{definition}

\begin{definition}\label{def-neighborhood-retract}
Let $q\in\N$.
A nonempty set $Y\subset\R^q$ is a \emph{Lipschitz neighborhood retract in Euclidean space} if there exist an open set $U\supset Y$ and a Lipschitz map $P:U\to Y$ such that $P|_Y=\mathrm{id}_Y$.
We call $P$ a \emph{Lipschitz retraction}.
\end{definition}

We equip $\Sph^n=\{z\in\R^{n+1}:|z|=1\}$ with the chordal metric $d(z,w)=|z-w|$.
Each $\Sph^n$ is a compact Lipschitz neighborhood retract via the radial projection $z\mapsto z/|z|$ on $N_{1/2}(\Sph^n)$.
We have $\Sph^0=\{-1,1\}$, and $\Sph^n$ is connected for $n\ge1$.

By McShane's extension theorem \cite[p.~29]{Go} applied coordinatewise, every $L$-Lipschitz map $f:A\to\R^q$, $A\subset Z$, admits a $\sqrt qL$-Lipschitz extension to $Z$.

\subsection{Graphs and expanders}

Unless explicitly called a multigraph, a \emph{graph} $G=(V,E)$ is simple and undirected, so $E\subset\{\{x,y\}:x,y\in V,\ x\ne y\}$.

\begin{definition}\label{def-graph}
A \emph{multigraph} is a triple $G=(V,E,\partial_G)$ consisting of a vertex set $V$, an edge set $E$, and an endpoint map $\partial_G:E\to\{A\subset V:1\le|A|\le2\}$.
For a simple graph, put $\partial_G(e)=e$.
An edge $e$ with $\partial_G(e)=\{v\}$ is a \emph{loop}, and distinct edges $e,e'$ with $\partial_G(e)=\partial_G(e')$ are \emph{parallel}.
\end{definition}

A vertex $v$ is incident to $e$ if $v\in\partial_G(e)$, and two vertices are adjacent if they are joined by an edge.
The \emph{degree} $\deg_G(v)$ of a vertex $v$ is the number of edges incident to $v$, counting parallel edges separately and each loop twice.
A graph is \emph{locally finite} if every vertex has finite degree and \emph{$D$-regular} if every vertex has degree $D$.
When $0<|V|<\infty$ and $|E|<\infty$, the \emph{average degree} is $|V|^{-1}\sum_{v\in V}\deg_G(v)=2|E|/|V|$.

\begin{definition}\label{def-walk}
A \emph{walk} of length $k\in\N_0$ is a sequence $P=(v_0,e_1,v_1,\ldots,e_k,v_k)$ satisfying $\partial_G(e_j)=\{v_{j-1},v_j\}$ $(1\le j\le k)$.
We write $V(P)=\{v_0,\ldots,v_k\}$ and $E(P)=\{e_1,\ldots,e_k\}$ for its vertex and edge sets, respectively.
A walk in which the vertices $v_0,\ldots,v_k$ are distinct is called a \emph{path} or a \emph{simple path}.
In a simple graph we may specify a walk by its vertex sequence alone.
We say that $G$ is \emph{connected} if $V\ne\varnothing$ and any two vertices are the endpoints of a walk.
\end{definition}

A \emph{subgraph} $F\subset G$ consists of a subset of vertices and a subset of edges with both endpoints in $V(F)$, with the endpoint map inherited from $G$.
We sometimes identify a walk $P$ with the subgraph having vertex set $V(P)$ and edge set $E(P)$.
A connected component is a maximal connected subgraph.
The \emph{induced subgraph} $G[U]$ on $U\subset V(G)$ contains all edges of $G$ with both endpoints in $U$.
For $P\subset E(G)$, let $G\setminus P$ denote the subgraph with $V(G\setminus P)=V(G)$ and $E(G\setminus P)=E(G)\setminus P$.
An edge $e$ with distinct endpoints $x,y$ is called a \emph{bridge} if there is no walk from $x$ to $y$ in $G\setminus\{e\}$.

For a connected graph $G$, the \emph{graph metric} $d_G(x,y)$ is the minimum length of a walk from $x$ to $y$.
Unless otherwise specified, $V(G)$ carries the graph metric $d_G$, and we write $\diam G=\diam V(G)$.

\begin{definition}\label{def-geometric-realization}
Let $G$ be a connected graph.
For each edge $e$ choose an ordering of its endpoints with $\partial_G(e)=\{a_e,b_e\}$ and put
\[
 |G|=\bigl(V(G)\sqcup(E(G)\times[0,1])\bigr)/{\sim},
 \qquad (e,0)\sim a_e,\quad(e,1)\sim b_e.
\]
Here $\sim$ is the equivalence relation generated by the indicated identifications.
We write $q_e(t)$ for the image of $(e,t)$ under the quotient map.
The space $|G|$ equipped with the path metric $d_{|G|}$ in which each edge has length $1$ is the \emph{geometric realization} of $G$ \cite[Section~2.3]{DK}.
More precisely, $d_{|G|}(x,y)$ is the infimum of the lengths of finite concatenations of subintervals of edges joining $x$ to $y$.
We identify vertices with their images in $|G|$.
\end{definition}

For a disconnected graph we take the geometric realization and the graph metric componentwise.
For a connected graph $G$, $|G|$ is complete and geodesic, $d_{|G|}|_{V(G)\times V(G)}=d_G$, and $\Lip q_e\le1$ \cite[Examples~2.11(5), Section~2.3 and Exercise~2.15(a,c,d)]{DK}.
If $G$ is locally finite, then $|G|$ is locally compact and hence proper by \cite[Theorem~2.13]{DK}.
If $G$ is finite, then $|G|$ is compact.
The map $|H|\to|G|$ induced by the inclusion of a subgraph $H\subset G$ is $1$-Lipschitz on each connected component.
In particular, $d_G(x,y)\le d_H(x,y)$ for vertices $x,y$ in the same component.
If $F:|G|\to Y$ satisfies $\Lip(F\circ q_e)\le L$ for every edge $e$, then $\Lip F\le L$ by the definition of the path metric.

\begin{definition}\label{def-cycles}
A \emph{simple cycle} of length $k\ge1$ is a walk $v_0,e_1,v_1,\ldots,e_k,v_k$ with $v_k=v_0$ in which the vertices $v_0,\ldots,v_{k-1}$ are distinct and the edges $e_1,\ldots,e_k$ are distinct, considered up to cyclic permutation and reversal.
We also refer to a simple cycle as a \emph{cycle}.
Since the vertex and edge sets are independent of the representative, we identify a cycle with the corresponding subgraph and write $V(C)$ and $E(C)$ for its vertex and edge sets.
A loop gives a cycle of length $1$, and two parallel edges between distinct vertices give a cycle of length $2$.
The \emph{girth} is $\operatorname{girth}(G)=\inf\{k\in\N:G\text{ has a cycle of length }k\}$.
A \emph{tree} is a connected graph without cycles.
\end{definition}

\begin{definition}\label{def-expanders}
For $S\subset V(G)$, the \emph{outer vertex boundary} $\partial_V S$ consists of the vertices outside $S$ adjacent to a vertex of $S$, and the \emph{edge boundary} $\partial_E S$ consists of the edges joining $S$ to $V(G)\setminus S$.
We write $\partial_V^G S$ and $\partial_E^G S$ to specify the graph.
Each vertex of $\partial_V S$ is incident to a boundary edge, so $|\partial_E S|\ge|\partial_V S|$.

For a finite graph $G$, a number $h>0$ is a \emph{vertex expansion constant} if
\begin{equation}\label{expansion-definition}
 |\partial_V S|\ge h|S|\qquad
 (S\subset V(G),\ 1\le |S|\le |V(G)|/2).
\end{equation}
A sequence $(G_i)_{i\in\N}$ of finite connected graphs is an \emph{expander sequence} if $|V(G_i)|\to\infty$, the maximum degrees of the $G_i$ have a common finite upper bound $\Delta\ge2$, and all the $G_i$ have a common vertex expansion constant $h>0$.
\end{definition}
In a graph of maximum degree at most $\Delta\ge2$, at most $\Delta^k$ walks of length $k$ start at $x$, and each vertex at distance $k$ is the endpoint of at least one such walk.
Hence
\begin{equation}\label{ball-cardinality}
 |\overline B_G(x,R)|\le1+\Delta+\cdots+\Delta^{\lfloor R\rfloor}
 \le\Delta^{R+1}\qquad(R\ge0).
\end{equation}

\subsection{Covers and dimension}

\begin{definition}\label{def-covers}
A family $\mathcal U$ of subsets of $Z$ is a \emph{cover} if $\bigcup\mathcal U=Z$.
Its \emph{multiplicity} is $\operatorname{mult}\mathcal U=\sup_{x\in Z}|\{U\in\mathcal U:x\in U\}|$ and its \emph{mesh} is $\operatorname{mesh}\mathcal U=\sup_{U\in\mathcal U}\diam U$.
A number $r>0$ is a \emph{Lebesgue number} of a cover if every open ball of radius $r$ lies in some member.
\end{definition}

\begin{definition}\label{def-nagata}
Let $r>0$ and $m\in\N$.
A family $\mathcal U$ is \emph{$r$-separated} if $\dist(U,V)>r$ for all distinct members $U,V\in\mathcal U$.
A cover of the form $\bigcup_{j=1}^m\mathcal U_j$ in which each $\mathcal U_j$ is $r$-separated is called an \emph{$m$-colored $r$-separated cover}.
Empty color classes are allowed.
The \emph{Nagata dimension} $\dim_N Z$ is the least $n\in\N_0$ for which there exists $C\ge1$ such that for every $r>0$ the space $Z$ admits an $(n+1)$-colored $r$-separated cover of mesh at most $Cr$ \cite[Proposition~2.5 (1), (4)]{LS}.
If no such $n$ exists, put $\dim_N Z=\infty$.
We call $C$ a \emph{linear control constant}.
\end{definition}
This is equivalent to the formulation in \cite[Proposition~2.5 (4)]{LS} up to a constant rescaling of $r$.

\begin{definition}\label{def-asdim}
The \emph{asymptotic dimension} $\asdim Z$ is the least $n\in\N_0$ such that for every $r>0$ there is a cover of $Z$ of finite mesh and multiplicity at most $n+1$ with Lebesgue number $r$ \cite[Proposition~14]{BD}.
If no such $n$ exists, put $\asdim Z=\infty$.
\end{definition}
The restriction $\mathcal U|_A=\{U\cap A:U\in\mathcal U,\ U\cap A\ne\varnothing\}$ preserves Lebesgue numbers and separation within each color and increases neither mesh nor multiplicity.
Thus both dimensions are monotone under inclusion.
A Nagata dimension bound with linear control constant $C$ also holds with the same $C$ after rescaling, since scale $r$ for $cd_Z$ corresponds to scale $r/c$ for $d_Z$.

Replacing each member of an $m$-colored $3r$-separated cover of mesh at most $D$ by its open $r$-neighborhood gives a cover of mesh at most $D+2r$ with Lebesgue number $r$.
Neighborhoods of distinct members of the same color are disjoint, so the multiplicity is at most $m$.
In particular, $\asdim Z\le\dim_N Z$.

\begin{definition}\label{def-covering-number}
For a compact metric space $Z$ and $r>0$, the \emph{covering number} $N_Z(r)$ is the least number of open balls of radius $r$ centered in $Z$ that cover $Z$.
\end{definition}

\begin{theorem}[Brodskiy, Dydak, Higes, and Mitra {\cite[Theorems~4.1 and~4.5]{BDHM}}]\label{standard-extension-facts}
Suppose that $\dim_N Z<\infty$.
Then for every integer $n\ge0$, we have $e_{\Sph^n}(Z)<\infty$ if and only if $\dim_N Z\le n$.
For $n=0$ the finite-dimensionality assumption is unnecessary.
\end{theorem}

\subsection{Coarse dimensions and the Higson corona}\label{prelim-coarse}

For $r>0$, a metric space $Z$ is \emph{$r$-discrete} if $d_Z(x,y)\ge r$ for all distinct $x,y\in Z$.

\begin{definition}\label{def-coarse-union}
Let $(V_i,d_i)_{i\in\N}$ be a sequence of finite metric spaces.
A metric $d_W$ on $W=\bigsqcup_i V_i$ makes $W$ a \emph{coarse disjoint union} if it restricts to $d_i$ on each $V_i$ and, for every $R>0$, only finitely many pairs $(i,j)$ with $i\ne j$ satisfy $\dist_W(V_i,V_j)\le R$.
\end{definition}

\begin{definition}\label{def-refinement}
For families $\mathcal U,\mathcal V\subset\mathcal P(Z)$, we say that $\mathcal V$ is a \emph{refinement} of $\mathcal U$, written $\mathcal V\prec\mathcal U$, if each member of $\mathcal V$ is contained in some member of $\mathcal U$.
\end{definition}

\begin{definition}\label{def-coarse-family}
For a family $\mathcal U$ of subsets of $Z$, its \emph{Lebesgue function} is
\[
 L_{\mathcal U}(x)=\sup\{r>0:B_Z(x,r)\subset U\text{ for some }U\in\mathcal U\}.
\]
We call $\mathcal U$ \emph{coarse} if for every $R>0$ we have $L_{\mathcal U}(x)>R$ outside some bounded set \cite[Definitions~3 and~5]{BD}.
\end{definition}
Equivalently, for every $R>0$ there is a bounded set $B\subset Z$ such that each ball $B_Z(x,R)$ with $x\notin B$ lies in some member of $\mathcal U$.
For the reverse implication, apply this condition with $2R$.

\begin{definition}\label{def-coarse-dimensions}
The \emph{major coarse dimension} $\dim_{\rm COARSE}Z$ is the least $n\in\N_0$ such that every coarse family in $Z$ admits a coarse refinement of multiplicity at most $n+1$.
Requiring this only for finite coarse families defines the \emph{coarse dimension} $\dim_{\rm coarse}Z$ \cite[Definition~14]{BD}.
In either case, the dimension is $\infty$ if no such $n$ exists.
\end{definition}

\begin{definition}\label{def-higson}
A map $f:Z\to Y$ is \emph{slowly oscillating} if for every $R,\varepsilon>0$ there exists a bounded set $B\subset Z$ such that
\[
 d_Y(f(x),f(y))<\varepsilon\qquad
 (x\in Z\setminus B,\ y\in Z,\ d_Z(x,y)\le R).
\]

Let $Z$ be proper and let $\mathcal H(Z)$ be the set of all continuous slowly oscillating maps $Z\to[0,1]$.
Put
\[
 \begin{gathered}
 \iota_Z:Z\longrightarrow[0,1]^{\mathcal H(Z)},\qquad
 \iota_Z(z)=(u(z))_{u\in\mathcal H(Z)},\\
 hZ=\overline{\iota_Z(Z)}\subset[0,1]^{\mathcal H(Z)}.
 \end{gathered}
\]
We call $hZ$ the \emph{Higson compactification} and $\nu Z=hZ\setminus\iota_Z(Z)$ the \emph{Higson corona}.
We identify $Z$ with its image under $\iota_Z$.
\end{definition}
The evaluation map $\iota_Z$ is a topological embedding, $hZ$ is compact Hausdorff, and $\iota_Z(Z)$ is an open dense subspace of it \cite[Section~6]{Dr}.
Thus $\nu Z$ is compact Hausdorff, and if $Z$ is unbounded, then $\nu Z\ne\varnothing$.

\begin{definition}\label{def-covering-dimension}
The \emph{covering dimension} $\dim T$ of a nonempty compact Hausdorff space $T$ is the least nonnegative integer $n$ such that for every finite open cover $\mathcal U$ there exists a finite open cover $\mathcal V$ satisfying $\mathcal V\prec\mathcal U$ and $\operatorname{mult}\mathcal V\le n+1$.
If no such $n$ exists, put $\dim T=\infty$.
\end{definition}
If $S\subset T$ is nonempty and closed, then $\dim S\le\dim T$ \cite[Section~2.1]{BDr}.

\begin{theorem}\label{coarse-background}
For an unbounded proper metric space $Z$ and an integer $n\ge0$, the following are equivalent.
\begin{enumerate}[label=\textup{(\arabic*)}]
\item $\dim\nu Z\le n$.
\item For every $\varepsilon>0$ there exists $\delta>0$ such that every map $f:A\to\Sph^n$, $A\subset Z$, satisfying
\[
 |f(x)-f(y)|\le\delta d_Z(x,y)+\delta\qquad(x,y\in A)
\]
admits an extension $F:Z\to\Sph^n$ satisfying
\[
 |F(x)-F(y)|\le\varepsilon d_Z(x,y)+\varepsilon
                  \qquad(x,y\in Z).
\]
\end{enumerate}
Moreover, $\dim_{\rm coarse}Z=\dim\nu Z$.
If $\asdim Z<\infty$, then $\dim\nu Z=\asdim Z$.
\end{theorem}
The equivalence of $(1)$ and $(2)$ is due to Dydak and Mitra \cite[Corollaries~4.9 and~7.2]{DM}.
The equality $\dim_{\rm coarse}Z=\dim\nu Z$ is given by \cite[Corollary~6]{BD}, and the equality for finite asymptotic dimension by \cite[Theorem~6.2]{Dr}.
In particular, for an unbounded proper $1$-discrete space $Z$ and an integer $n\ge0$, we have
\begin{equation}\label{lipschitz-to-corona}
 e_{\Sph^n}(Z)<\infty\quad\Longrightarrow\quad\dim\nu Z\le n.
\end{equation}
Indeed, take $E>e_{\Sph^n}(Z)$ and put $\delta=\varepsilon/(2E)$ for $\varepsilon>0$.
By $1$-discreteness, any $f$ as in Theorem~\ref{coarse-background}(2) is $2\delta$-Lipschitz and hence admits an extension with $\Lip F\le 2E\delta=\varepsilon$.

If $Z$ is proper and $A\subset Z$ is closed and nonempty, the inclusion $A\hookrightarrow Z$ extends to a homeomorphism $hA\cong\overline A^{\,hZ}$ \cite[Theorem~1.4]{DKU}.
Under this identification, $\nu A=\overline A^{\,hZ}\cap\nu Z$, so $\nu A$ is a closed subspace of $\nu Z$.

For each integer $n\ge1$, equip $\Z^n$ with the $\ell_1$ metric $d_1(x,y)=\sum_{j=1}^n|x_j-y_j|$.
The formula for the asymptotic dimension of an abelian group \cite[Theorem~69]{BDr} gives $\asdim\Z^n=n$.
The Euclidean and $\ell_1$ metrics on $\R^n$ satisfy $|x-y|\le d_1(x,y)\le\sqrt n\,|x-y|$.
We deduce $\dim_N\Z^n\le n$ from $\dim_N\R^n=n$ \cite[p.~3633, immediately after Proposition~2.5]{LS} by restricting covers.
Indeed, $r$-separation in the Euclidean metric is preserved in the $\ell_1$ metric, and the mesh increases by a factor of at most $\sqrt n$.
By $\asdim\le\dim_N$, Theorem~\ref{standard-extension-facts}, and Theorem~\ref{coarse-background}, we obtain
\[
 \dim_N\Z^n=\asdim\Z^n=n,\qquad
 e_{\Sph^n}(\Z^n)<\infty,\qquad \dim\nu\Z^n=n.
\]

\section{Expanders with uniform Lipschitz extension properties}

\subsection{Extensions on sparse graphs}

\begin{lemma}\label{target-quasiconvex}
Every compact connected Lipschitz neighborhood retract $Y\subset\R^q$ is $Q$-quasiconvex for some $Q\ge1$.
Moreover, for some $\rho>0$ and $M\ge1$ there exists an $M$-Lipschitz retraction $P:N_\rho(Y)\to Y$.
\end{lemma}
\begin{proof}
Take an open neighborhood $U\supset Y$ and a Lipschitz retraction $R:U\to Y$.
By compactness of $Y$, we can choose $\rho>0$ such that $N_\rho(Y)\subset U$.
Set $P=R|_{N_\rho(Y)}$ and $M=\max\{1,\Lip R\}$.
If $y,z\in Y$ and $|y-z|<\rho$, then points on the line segment satisfy $\dist((1-s)y+sz,Y)\le s|y-z|<\rho$ $(0\le s\le1)$.
Thus $\gamma_{yz}(s)=P((1-s)y+sz)$ defines a path from $y$ to $z$ of length at most $M|y-z|$.

Choose a finite $\rho/8$-net $\{y_1,\ldots,y_k\}\subset Y$ and put $U_j=Y\cap B_{\R^q}(y_j,\rho/4)$.
On the vertex set $[k]$, join $i\ne j$ by an edge whenever $U_i\cap U_j\ne\varnothing$.
This graph is connected since $Y$ is connected.
Adjacent centers are at distance less than $\rho/2$.
Given $y,z\in Y$, choose centers within distance $\rho/8$ of the respective points and join the centers by a path with at most $k-1$ edges.
Concatenating the local paths constructed above gives a path joining $y,z$ of length at most
\[
 M\left(\frac{\rho}{4}+\frac{(k-1)\rho}{2}\right)
 \le\frac{Mk\rho}{2}.
\]
Using this path for $|y-z|\ge\rho/2$ and $\gamma_{yz}$ for $|y-z|<\rho/2$, we see that $Y$ is $Q$-quasiconvex with $Q=Mk$.
\end{proof}

\begin{lemma}\label{relative-addition}
Let $Z$ be a metric space, let $A,T\subset Z$, and let $Y$ be a complete metric space.
If $E\ge1$ is an extension constant for $(T,Y)$, then every $L$-Lipschitz map $f:A\to Y$ extends to a map $F:A\cup T\to Y$ with $\Lip F\le11EL$.
\end{lemma}
\begin{proof}
Let $A_0$ be the closure of $A$ in $A\cup T$ and extend $f$ by continuity to $f_0:A_0\to Y$.
Put $d_x=d_Z(x,A_0)$ for $x\in A\cup T$.
Then $d_x>0$ on $T\setminus A_0$ and $|d_x-d_{x'}|\le d_Z(x,x')$.

By Zorn's lemma, choose a maximal subset $W\subset T\setminus A_0$ such that $5d_Z(w,w')\ge d_w+d_{w'}$ for distinct $w,w'\in W$.
For each $x\in T\setminus A_0$, maximality gives $w\in W$ with $5d_Z(x,w)<d_x+d_w$ (take $w=x$ if $x\in W$).
Since $d_x+d_w\le2d_x+d_Z(x,w)$, we have
\begin{equation}\label{relative-net-distance}
 d_Z(x,w)<\frac{d_x}{2},\qquad d_w<\frac{3d_x}{2}.
\end{equation}

For each $w\in W$, choose $a_w\in A_0$ with $d_Z(w,a_w)<2d_w$.
Put $S=W\sqcup(A_0\cap T)$ and set $a_z=z$ for $z\in A_0\cap T$.
Define $g:S\to Y$ by $g(z)=f_0(a_z)$.
Consider distinct points $z,z'\in S$.
If $z,z'\in W$, the choice of $W$ gives $d_z+d_{z'}\le5d_Z(z,z')$.
Otherwise at least one of the points belongs to $A_0$, so $d_z+d_{z'}\le d_Z(z,z')$.
Since $d_Z(z,a_z)\le2d_z$ for all $z\in S$, we obtain
\[
 \begin{aligned}
 d_Y(g(z),g(z'))
 &\le Ld_Z(a_z,a_{z'})
 \le L\bigl(2d_z+d_Z(z,z')+2d_{z'}\bigr)\\
 &\le11L\,d_Z(z,z').
 \end{aligned}
\]
Extend $g$ to $\bar g:T\to Y$ with $\Lip\bar g\le11EL$.
Since $f_0$ and $\bar g$ agree on $A_0\cap T$, they define an extension $F:A\cup T\to Y$ of $f$.
We have $\Lip(F|_{A_0})\le L$ and $\Lip(F|_T)\le11EL$.
For $x\in T\setminus A_0$ and $a\in A_0$, choose $w\in W$ as in \eqref{relative-net-distance}.
Then
\[
 \begin{aligned}
 d_Y(F(x),F(a))
 &\le d_Y(\bar g(x),\bar g(w))+d_Y(f_0(a_w),f_0(a))\\
 &\le11EL\,d_Z(x,w)+L\bigl(2d_w+d_Z(w,x)+d_Z(x,a)\bigr)\\
 &\le\frac{11E}{2}Ld_x+L\left(\frac72d_x+d_Z(x,a)\right)\\
 &\le\left(\frac{11E}{2}+\frac92\right)Ld_Z(x,a)
 \le11EL\,d_Z(x,a).
 \end{aligned}
\]
The last two inequalities follow from $d_x\le d_Z(x,a)$ and $E\ge1$.
Hence $\Lip F\le11EL$.
\end{proof}

For $Y=\Sph^n$, the following corollary gives an affirmative answer to \cite[Problem~4.7]{BDHM}.

\begin{corollary}\label{finite-union-extension}
For subspaces $A,B$ of a common metric space and a complete metric space $Y$, we have
\[
 e_Y(A\cup B)\le121\,e_Y(A)e_Y(B).
\]
\end{corollary}
\begin{proof}
It suffices to consider the case in which the right-hand side is finite.
Take $E_A>e_Y(A)$ and $E_B>e_Y(B)$, and consider an $L$-Lipschitz map $f:D\to Y$ defined on $D\subset A\cup B$.
Applying Lemma~\ref{relative-addition} first with $T=A$ and then with $T=B$ gives an extension $F:A\cup B\to Y$ with $\Lip F\le121E_AE_BL$.
Taking the infimum over $E_A,E_B$ proves the claim.
\end{proof}

\begin{lemma}\label{tree-extension}
For each $Q\ge1$ there exists $E_Q<\infty$ such that $e_Y(T)\le E_Q$ for every metric tree $T$ and every complete $Q$-quasiconvex metric space $Y$.
\end{lemma}
\begin{proof}
Lang and Schlichenmaier \cite[Lemma~3.1 and the proof of Theorem~3.2]{LS} apply their covering lemma to the distance from a basepoint in $T$ with $\lambda=1$ and $\mu=1/2$.
Thus for every $s>0$ there is a cover of $T$ of mesh at most $cs$ such that each subset of diameter at most $s$ meets at most two members, with $c$ independent of $T$.
Moreover, by $Q$-quasiconvexity, every map $a:\Sph^0\to Y$ extends to a map $\gamma:[-1,1]\to Y$ with $\Lip\gamma\le\tfrac{Q}{2}d_Y(a(-1),a(1))=Q\Lip a$.
Any $Y$-valued Lipschitz map on a nonempty set $A\subset T$ extends to $\overline A$ with the same Lipschitz constant by completeness of $Y$.
The same cover estimates hold upon restriction to $T\setminus\overline A$.
Applying \cite[Theorem~1.5]{LS} with $n=1$, $X=T$, and $Z=\overline A$ therefore gives an extension constant depending only on $c,Q$.
\end{proof}

\begin{lemma}\label{one-cycle-extension}
For each $Q\ge1$ there exists $T_Q<\infty$ such that
\[
 e_Y(V(H))\le e_Y(|H|)<T_Q
\]
whenever $H$ is a finite connected graph with at most one cycle and $Y$ is a complete $Q$-quasiconvex metric space.
\end{lemma}
\begin{proof}
The first inequality follows from the isometric inclusion $V(H)\subset |H|$.
Take $T_Q>121E_Q^2$, where $E_Q$ is as in Lemma~\ref{tree-extension}.
If $H$ is a tree, then $|H|$ is a metric tree, so $e_Y(|H|)\le E_Q$.

If $H$ is not a tree, let $C$ be its unique cycle and put $J=|C|$ and $c=|E(C)|$.
Each connected component of $H\setminus E(C)$ is a tree meeting $V(C)$ in exactly one point.
Indeed, a cycle in such a component, or a path joining two distinct vertices of $V(C)$ whose interior misses $C$, would give a cycle different from $C$.
A component disjoint from $V(C)$ would contradict the connectedness of $H$.
Write $F_v$ for the component containing $v\in V(C)$.
Then $|F_v|\cap J=\{v\}$ and $|H|=J\cup\bigcup_{v\in V(C)}|F_v|$.

Choose two closed arcs of length $c/2$ such that $J=J_1\cup J_2$ and set
\[
 T_i=J_i\cup\bigcup_{v\in V(C)\cap J_i}|F_v|
 \qquad(i=1,2).
\]
The endpoints of the arcs may lie in the interiors of edges.
Each $T_i$ is a metric tree in its intrinsic path metric, and $|H|=T_1\cup T_2$.
The inclusion $T_i\hookrightarrow |H|$ is isometric since each $|F_v|$ meets the cycle only at $v$ and any two points of $J_i$ are joined in $J_i$ by a shortest arc of $J$.
By Corollary~\ref{finite-union-extension} and Lemma~\ref{tree-extension},
\[
 e_Y(|H|)\le121\,e_Y(T_1)e_Y(T_2)\le121E_Q^2<T_Q.
\]
\end{proof}

\begin{definition}\label{def-graph-path-operations}
Let $G$ be a finite connected graph of minimum degree at least $2$ that is not a cycle, and put $B=\{v\in V(G):\deg_G(v)\ge3\}$.
Consider walks $P=v_0,e_1,v_1,\ldots,e_k,v_k$ $(k\ge1)$ satisfying $v_0,v_k\in B$ and $v_1,\ldots,v_{k-1}\in V(G)\setminus B$, with pairwise distinct edges and pairwise distinct internal vertices.
We allow $v_0=v_k$ and identify each such walk with its reverse.
Let $\mathcal P$ denote the set of equivalence classes.
The multigraph $M$ defined by
\[
 V(M)=B,\qquad E(M)=\mathcal P,\qquad
 \partial_M([P])=\{v_0,v_k\}
\]
is obtained from $G$ by \emph{suppressing the vertices of degree $2$}.
\end{definition}
We have $B\ne\varnothing$, and each connected component of $G[V(G)\setminus B]$ is a single vertex or a simple path.
Indeed, every component has maximum degree at most $2$.
A component containing a cycle would itself be a connected component of $G$, contradicting the assumptions on $G$.
Thus, for any choice of representatives $P_\alpha$ $(\alpha\in E(M))$, we have
\[
 E(G)=\bigsqcup_{\alpha\in E(M)}E(P_\alpha),\qquad
 V(G)\setminus B
 =\bigsqcup_{\alpha\in E(M)}
   \bigl(V(P_\alpha)\setminus\partial_M(\alpha)\bigr).
\]
Moreover, $\deg_M(v)=\deg_G(v)$ for each $v\in B$.

\begin{lemma}\label{separated-deletion}
Let $H$ be a finite connected graph in which every nonempty subgraph has average degree at most $2+\delta$, where $\delta\ge0$.
Suppose that $t\ge2$ and $\delta t\le1/60$.
Then there is a set $P\subset E(H)$ such that
\[
 \dist_H(e,e')\ge3t\qquad(e,e'\in P,\ e\ne e')
\]
and every connected component of $H\setminus P$ is either a tree or a graph with exactly one simple cycle.
Here the distance between two edges is the minimum distance in $H$ between their endpoints.
\end{lemma}
\begin{proof}
Let $F\subset H$ be a connected subgraph of minimum degree at least $2$ that is not $2$-regular.
Let $M_F$ be the multigraph obtained by suppressing vertices of degree $2$, and put $v=|V(F)|$, $b=|V(M_F)|>0$, and $e=|E(M_F)|$.
Choose walks $Q_1,\ldots,Q_e$ in $F$ representing the edges of $M_F$, and write $\ell_\alpha$ for the length of $Q_\alpha$.
By the partitions of the edge and vertex sets and the degree identity following Definition~\ref{def-graph-path-operations}, we have
\[
 2e\ge3b>0,\qquad
 \sum_{\alpha=1}^{e}(\ell_\alpha-1)=v-b,\qquad
 |E(F)|=\sum_{\alpha=1}^{e}\ell_\alpha=v+e-b.
\]
By assumption, $2(v+e-b)\le(2+\delta)v$, and hence $\delta v\ge2(e-b)\ge2e/3>0$.
Thus no such $F$ exists if $\delta=0$.
If $\delta>0$, some $Q_\alpha$ has length $\ell$ satisfying
\[
 \ell\ge\frac1e\sum_{\alpha=1}^{e}\ell_\alpha
 =\frac{v+e-b}{e}\ge\frac ve
 \ge\frac{2}{3\delta}\ge40t.
\]

Set $V_0=V(H)$ and $H_j=H[V_j]$.
Whenever $V_j\ne\varnothing$, define $D_j\subset V_j$ as follows.
\begin{enumerate}
\item[(i)] If there is a vertex with $\deg_{H_j}(u)\le1$, choose such a vertex $u_j$ and put $D_j=\{u_j\}$.
\item[(ii)] If $H_j$ has minimum degree at least $2$ and has a $2$-regular connected component, choose such a component $C_j$ and put $D_j=V(C_j)$.
\item[(iii)] If $H_j$ has minimum degree at least $2$ and has no $2$-regular connected component, choose a component $F_j$.
By the estimate above, there is a walk $Q_j=(v_{j,0},\ldots,v_{j,\ell_j})$ of length $\ell_j\ge40t$ representing an edge after suppression of the vertices of degree $2$.
Each of its internal vertices has degree $2$ in $H_j$.
Put $k_j=\lfloor\ell_j/2\rfloor$ and set
\[
 D_j=I_j=\{v_{j,1},\ldots,v_{j,\ell_j-1}\},\qquad
 e_j=\{v_{j,k_j},v_{j,k_j+1}\}.
\]
Since $\ell_j\ge40t\ge80$, we have $e_j\subset I_j$.
\end{enumerate}
In all cases put $V_{j+1}=V_j\setminus D_j$.
Since $D_j\ne\varnothing$, we have $V_m=\varnothing$ for some $m\le|V(H)|$.
Set $\mathcal J=\{j\in\{0,\ldots,m-1\}:\text{case (iii) applies}\}$ and $P=\{e_j:j\in\mathcal J\}$.
Since $e_j\subset D_j$ and the sets $D_j$ are pairwise disjoint, the edges $e_j$ $(j\in\mathcal J)$ are distinct.

We claim that for each $0\le j\le m$ and all $x,y\in V_j$ with $d_H(x,y)<3t$, the vertices $x,y$ lie in the same connected component of $H_j$ and
\begin{equation}\label{short-distance-invariant}
 d_{H_j}(x,y)=d_H(x,y).
\end{equation}
For $j=0$ this follows from $H_0=H$.
Assume that the claim holds for some $j<m$ and let $x,y\in V_{j+1}$ satisfy $d_H(x,y)<3t$.
By the induction hypothesis there exists a shortest path $\sigma$ in $H_j$ of length $d_H(x,y)<3t$, and $\sigma$ is simple.

In case (i), since $\deg_{H_j}(u_j)\le1$, the vertex $u_j$ cannot be an internal vertex of a simple path with both endpoints in $V_{j+1}$.
In case (ii), $C_j$ is a component of $H_j$ and $x,y\notin V(C_j)$, so $V(\sigma)\cap V(C_j)=\varnothing$.
In case (iii), the only edges of $H_j$ incident to $I_j$ belong to $E(Q_j)$, and each vertex of $I_j$ has degree $2$.
Thus, if $V(\sigma)\cap I_j\ne\varnothing$, some subwalk of $\sigma$ coincides with $Q_j$ or its reverse.
If $v_{j,0}\ne v_{j,\ell_j}$, then $\operatorname{length}(\sigma)\ge\ell_j\ge40t$, contradicting $\operatorname{length}(\sigma)<3t$.
If $v_{j,0}=v_{j,\ell_j}$, then $\sigma$ visits the same vertex twice, contradicting simplicity.
In all cases $V(\sigma)\cap D_j=\varnothing$, so $\sigma\subset H_{j+1}$, proving the induction step.

Let $j,j'\in\mathcal J$ with $j<j'$, and take $z\in e_j$ and $z'\in e_{j'}$.
Then $z\in V_j$ and $z'\in V_{j'}\subset V_{j+1}\subset V_j$.
If $d_H(z,z')<3t$, then \eqref{short-distance-invariant} gives $d_{H_j}(z,z')=d_H(z,z')<3t$.
On the other hand, since $z\in\{v_{j,k_j},v_{j,k_j+1}\}$ and $z'\notin I_j$, every path in $H_j$ from $z$ to $z'$ contains either $v_{j,0}$ or $v_{j,\ell_j}$.
Each vertex of $I_j$ has degree $2$, so
\[
 d_{H_j}(z,z')\ge\min\{k_j,\ell_j-k_j-1\}
 \ge\frac{\ell_j}{2}-1\ge20t-1>3t,
\]
a contradiction.
Hence $d_H(z,z')\ge3t$.

Set $R_j=\bigl(V_j,E(H_j)\setminus P\bigr)$ $(0\le j\le m)$.
Then $R_m$ is the empty graph.
For any $j<m$ and $i\in\mathcal J$, if $i<j$, then $e_i\cap V_j=\varnothing$, and if $i>j$, then $e_i\subset V_{j+1}$.
Consequently,
\[
 P\cap\bigl(E(H_j)\setminus E(H_{j+1})\bigr)
 =\begin{cases}
 \{e_j\},&j\in\mathcal J,\\
 \varnothing,&j\notin\mathcal J.
 \end{cases}
\]

Suppose that every connected component of $R_{j+1}$ contains at most one simple cycle.
In case (i), $V(R_j)=V(R_{j+1})\sqcup\{u_j\}$ and $E(R_j)\setminus E(R_{j+1})=\{a\in E(H_j):u_j\in a\}$, and the latter set has cardinality at most $1$.
Thus no simple cycle contains $u_j$, and each component of $R_j$ contains at most one component of $R_{j+1}$.
In case (ii), we have a disjoint union of graphs $R_j=R_{j+1}\sqcup C_j$, and $C_j$ contains exactly one simple cycle.

In case (iii), regard the subwalks $J_j^-=(v_{j,0},\ldots,v_{j,k_j})$ and $J_j^+=(v_{j,k_j+1},\ldots,v_{j,\ell_j})$ of $Q_j$ as subgraphs.
In $H_j$, every edge incident to a vertex of $I_j$ belongs to $E(Q_j)$, since each such vertex has degree $2$ in $H_j$.
Since $E(Q_j)\subset E(H_j)\setminus E(H_{j+1})$, the identity above gives $P\cap E(Q_j)=\{e_j\}$.
Hence
\[
 \begin{gathered}
 V(R_j)=V(R_{j+1})\cup V(J_j^-)\cup V(J_j^+),\\
 E(R_j)=E(R_{j+1})\sqcup E(J_j^-)\sqcup E(J_j^+),\\
 V(J_j^-)\cap V(R_{j+1})=\{v_{j,0}\},\qquad
 V(J_j^+)\cap V(R_{j+1})=\{v_{j,\ell_j}\},\\
 V(J_j^-)\cap V(J_j^+)=\{v_{j,0}\}\cap\{v_{j,\ell_j}\}.
 \end{gathered}
\]
The intersection identities above show that every edge in $E(J_j^-)\cup E(J_j^+)$ is a bridge of $R_j$.
Thus every simple cycle of $R_j$ is contained in $R_{j+1}$, and each component of $R_j$ contains exactly one component of $R_{j+1}$.
In all three cases, each component of $R_j$ contains at most one simple cycle.
Backward induction gives the same conclusion for $R_0=H\setminus P$.
\end{proof}

\begin{lemma}\label{sparse-extension}
Suppose that $H$ and $\delta,t$ satisfy the hypotheses of Lemma~\ref{separated-deletion}, and let $Y$ be a complete $Q$-quasiconvex metric space of diameter $D<\infty$.
For every subset $A\subset V(H)$ and every $L$-Lipschitz map $f:A\to Y$, there exists an extension $F:V(H)\to Y$ of $f$ such that
\[
 \Lip F\le T_Q\max\left\{3L,\frac{D}{3t}\right\}.
\]
Here $T_Q$ is the constant from Lemma~\ref{one-cycle-extension}, and the Lipschitz constants of $f,F$ are measured with respect to the original graph metric $d_H$.
\end{lemma}
\begin{proof}
Fix the edge set $P$ from Lemma~\ref{separated-deletion}.
For each $e\in P$, choose $a_e\in A$ such that $d_H(a_e,e)=\min_{a\in A}d_H(a,e)$.
If $e\cap A\ne\varnothing$, the minimum is $0$, so $a_e\in e\cap A$.
Set $B=A\cup\bigcup_{e\in P}e$ and define
\[
 g:B\to Y,\qquad
 g(z)=\begin{cases}
 f(z),&z\in A,\\
 f(a_e),&z\in e\setminus A,\ e\in P.
 \end{cases}
\]
By Lemma~\ref{separated-deletion}, distinct edges $e,e'\in P$ have no common endpoint, so $g$ is well defined.
For $z,z'\in A$, we have $d_Y(g(z),g(z'))\le Ld_H(z,z')$.
For $z\in e\setminus A$ and $a\in A$, the length of the edge and the choice of $a_e$ give
\[
 d_H(z,a_e)\le1+d_H(a_e,e)
 \le1+d_H(a,e)\le1+d_H(z,a).
\]
Since $z\notin A$, we have $d_H(z,a)\ge1$, and hence
\[
 \begin{aligned}
 d_Y(g(z),g(a))
 &\le Ld_H(a_e,a)
 \le L\bigl(d_H(a_e,z)+d_H(z,a)\bigr)\\
 &\le L\bigl(1+2d_H(z,a)\bigr)
 \le3L\,d_H(z,a).
 \end{aligned}
\]
Let $z\in e\setminus A$ and $z'\in e'\setminus A$.
If $e=e'$, then $g(z)=g(z')$.
If $e\ne e'$, the separation estimate in Lemma~\ref{separated-deletion} gives $d_Y(g(z),g(z'))\le D\le\frac{D}{3t}d_H(z,z')$.
Thus, setting $M=\max\{3L,D/(3t)\}$, we obtain $\Lip g\le M$ with respect to the original metric $d_H$.

For each connected component $C$ of $H\setminus P$, let $B_C=B\cap V(C)$.
Since $d_H\le d_C$ on $V(C)$, the restriction $g|_{B_C}$ is $M$-Lipschitz with respect to $d_C$.
Since $C$ has at most one cycle, Lemma~\ref{one-cycle-extension} gives $e_Y(V(C))<T_Q$.
Extend $g|_{B_C}$ to $F_C:V(C)\to Y$ with $\Lip_{d_C} F_C\le T_QM$.
The maps $F_C$ together define an extension $F:V(H)\to Y$ of $g$.
On each edge outside $P$ the images of the endpoints are at distance at most $T_QM$.
On each edge in $P$ both endpoints lie in $B$, where $F=g$, so this distance is at most $M$.
Summing along shortest paths in $H$ gives $\Lip_{d_H} F\le T_QM$.
\end{proof}

\Needspace{6\baselineskip}

\subsection{Construction of the expanders}

\begin{theorem}\label{short-cycle-limit}
Fix integers $d,g\ge2$.
Given independent uniformly distributed random permutations $\pi_1,\ldots,\pi_d$ of $[N]$, define a multigraph $\mathcal M_N$ by
\[
 V(\mathcal M_N)=[N],\qquad E(\mathcal M_N)=[d]\times[N],\qquad
 \partial_{\mathcal M_N}(j,v)=\{v,\pi_j(v)\}.
\]
Then $\mathcal M_N$ is $2d$-regular.
Put $a(d,k)=(2d-1)^k-1+2d$ for even $k$ and $a(d,k)=(2d-1)^k+1$ for odd $k$.
Then
\[
 \lim_{N\to\infty}\mathbb P\{\operatorname{girth}(\mathcal M_N)>g\}
 =\exp\!\left(-\sum_{k=1}^g\frac{a(d,k)}{2k}\right)>0.
\]
\end{theorem}
\begin{proof}
Each permutation contributes two to the degree of every vertex, so $\mathcal M_N$ is $2d$-regular.
Let $C_k^{(N)}$ be the number of cycles of length $k$ in $\mathcal M_N$, and let $Z_1,\ldots,Z_g$ be independent Poisson random variables with $\mathbb E Z_k=a(d,k)/(2k)$ $(1\le k\le g)$.
By \cite[Theorem~11]{DJPP}, there is an absolute constant $C_2>0$ such that the total variation distance satisfies
\[
 d_{\mathrm{TV}}\!\left(
 (C_1^{(N)},\ldots,C_g^{(N)}),(Z_1,\ldots,Z_g)
 \right)\le\frac{C_2(2d-1)^{2g}}{N}.
\]
Since $\operatorname{girth}(\mathcal M_N)>g$ is equivalent to $C_1^{(N)}=\cdots=C_g^{(N)}=0$, independence shows that the probability of this event converges as $N\to\infty$ to $\mathbb P(Z_1=\cdots=Z_g=0)=\exp(-\sum_{k=1}^g a(d,k)/(2k))$.
\end{proof}

\begin{lemma}\label{random}
There exist constants $h,C_s>0$ and a sequence $(G_i)_{i\ge1}$ of finite connected simple $40$-regular graphs such that $|V(G_i)|\to\infty$ and $\operatorname{girth}(G_i)\to\infty$.
Moreover, for each $G=G_i$ with $N=|V(G)|$, we have
\begin{align}
 |\partial_V S|&\ge h|S|
 &&(S\subset V(G),\ 1\le |S|\le N/2),\label{random-expansion}\\
 |E(G[U])|&\le |U|\left(1+\frac{C_s}{\log(N/|U|)}\right)
 &&(U\subset V(G),\ 1\le |U|\le N/2).\label{random-sparsity}
\end{align}
\end{lemma}
\begin{proof}
Use the permutation model $\mathcal M_N$ of Theorem~\ref{short-cycle-limit} with $d=20$ and permutations $\sigma_1,\ldots,\sigma_{20}$.
Let $\mathcal G_N$ be the simple graph obtained from $\mathcal M_N$ by deleting loops and replacing parallel edges by a single edge.
For $K,V\subset[N]$ of sizes $k,v$ with $0\le k\le v$ and $v\ge1$, we have
\[
 \mathbb P\{\sigma_j(K)\subset V\}
 =\prod_{r=0}^{k-1}\frac{v-r}{N-r}
 \le(v/N)^k.
\]
The bound also holds for $k>v$, when the probability is zero.

For an integer $1\le s\le N/2$, put
\[
 \alpha_{N,s}
 =\mathbb P\{\exists S\subset[N]:|S|=s,\ |\partial_V^{\mathcal G_N}S|<s/10\},
 \qquad k=\lfloor s/10\rfloor.
\]
If this event occurs, then $|\partial_V^{\mathcal G_N}S|\le k$, so there exists $T\subset[N]\setminus S$ such that $|T|=k$ and $\sigma_j(S)\subset S\cup T$ $(1\le j\le20)$.
Independence of the permutations and the union bound give
\[
 \begin{aligned}
 \alpha_{N,s}
 &\le\binom Ns\binom{N-s}k(1.1s/N)^{20s}
 \le\bigl[A_*(s/N)^{18.9}\bigr]^s,\\
 A_*&=e(10e)^{1/10}(1.1)^{20}.
 \end{aligned}
\]
Here we used $\binom Ns\le(eN/s)^s$ and $\binom Nk\le(10eN/s)^{s/10}$.
For $k\ge1$, the latter follows from the monotonicity of $t\mapsto t\log(eN/t)$ on $(0,N]$, and it also holds for $k=0$.
Setting $\rho=A_*2^{-18.9}<1$, we obtain
\[
 \alpha_{N,s}\le\rho^s\quad(1\le s\le N/2),\qquad
 \alpha_{N,s}\longrightarrow0\quad(N\to\infty,\ s\text{ fixed}).
\]

Next, for an integer $1\le u\le N/2$ and a set $U\subset[N]$ with $|U|=u$, we have
\[
 |E(\mathcal G_N[U])|
 \le\bigl|\{(j,x)\in[20]\times U:\sigma_j(x)\in U\}\bigr|
 \le20u.
\]
For any $\ell$ prescribed distinct pairs $(j,x)$ in $[20]\times U$, the probability that $\sigma_j(x)\in U$ for all of them is at most $(u/N)^\ell$.
To see this, group the pairs according to $j$ and use the preceding permutation estimate and independence.
Thus, for an integer $u<\ell\le20u$,
\[
 \begin{aligned}
 &\mathbb P\{\exists U\subset[N]:|U|=u,\ |E(\mathcal G_N[U])|\ge\ell\}\\
 &\qquad\le\binom Nu\binom{20u}{\ell}(u/N)^\ell
 \le B_*^u(u/N)^{\ell-u},\qquad B_*=e2^{20}.
 \end{aligned}
\]
For $\ell>20u$ the left-hand side is $0$.
Set $C_s=\log B_*+3$ and put
\[
 \begin{aligned}
 \ell_{N,u}
 &=\left\lfloor u\left(1+\frac{C_s}{\log(N/u)}\right)\right\rfloor+1,\\
 \beta_{N,u}
 &=\mathbb P\{\exists U\subset[N]:|U|=u,\ |E(\mathcal G_N[U])|\ge\ell_{N,u}\}.
 \end{aligned}
\]
Since $\ell_{N,u}-u>C_su/\log(N/u)$ and $\ell_{N,u}-u\ge1$, the preceding bounds give
\[
 \beta_{N,u}\le\min\{e^{-3u},\,B_*^u u/N\}.
\]

Set $h=1/10$ and let $\mathcal E_N$ be the event that $\mathcal G_N$ satisfies \eqref{random-expansion} and \eqref{random-sparsity}.
For fixed $s,u$ we have $\alpha_{N,s},\beta_{N,u}\to0$, and the bounds $\rho^s,e^{-3u}$ are summable.
Splitting each sum into a fixed finite part and a tail gives
\[
 \mathbb P(\mathcal E_N^c)
 \le\sum_{s=1}^{\lfloor N/2\rfloor}\alpha_{N,s}
   +\sum_{u=1}^{\lfloor N/2\rfloor}\beta_{N,u}
 \longrightarrow0.
\]
For each fixed integer $g\ge2$, Theorem~\ref{short-cycle-limit} gives $\mathbb P\{\operatorname{girth}(\mathcal M_N)>g\}\to p_g>0$.
Hence
\[
 \mathbb P\bigl(\{\operatorname{girth}(\mathcal M_N)>g\}\cap\mathcal E_N\bigr)
 \longrightarrow p_g>0.
\]
On this event $\mathcal M_N$ has neither loops nor parallel edges, and $\mathcal G_N$ is a simple $40$-regular graph of girth greater than $g$.
Starting with $N_0=0$, fix $g=i+2$ at step $i$ and choose $N_i>N_{i-1}$ large enough that this event has positive probability for $N=N_i$.
Choose a realization $G_i$ of $\mathcal G_{N_i}$ on this event.
Then $G_i$ satisfies \eqref{random-expansion} and \eqref{random-sparsity} and has girth greater than $i+2$.
It is connected by \eqref{random-expansion}, since otherwise a component with at most $N_i/2$ vertices would have empty outer vertex boundary.
\end{proof}

\Needspace{6\baselineskip}

\subsection{Uniform Lipschitz extensions}

\begin{proposition}\label{uniform-vertex-extension}
Let $\mathcal G$ be a family of finite connected graphs satisfying \eqref{random-expansion} and \eqref{random-sparsity} with common constants $h,C_s>0$ and $N=|V(G)|$ for each $G\in\mathcal G$.
For every compact connected Lipschitz neighborhood retract $Y\subset\R^q$, there exists a constant $E=E(Y,h,C_s)<\infty$ such that
\[
 \sup_{G\in\mathcal G} e_Y(V(G))\le E.
\]
\end{proposition}
\begin{proof}
For maps with sufficiently small Lipschitz constant, we first extend the coordinates of the given map to the entire graph.
Expansion implies that the resulting map is concentrated near a coordinatewise median.
The exceptional set induces a graph sufficiently sparse for Lemma~\ref{sparse-extension} to apply to each of its connected components.

Put $D=\diam Y$.
If $D=0$, we can take $E=1$.
Otherwise, by Lemma~\ref{target-quasiconvex}, choose $a>0$ and a Lipschitz retraction $P:N_{4a}(Y)\to Y$.
Put $M_P=\max\{1,\Lip P\}$ and let $Q$ be a quasiconvexity constant for $Y$ from the same lemma.
Define
\[
 \begin{gathered}
 c_h=\log(1+h),\qquad
 A_0=q(1+h),\qquad b_0=\frac{c_ha}{2\sqrt q},\\
 C_0=\sqrt q\max\{M_P,D/a\},\qquad
 C_1=\frac{4C_s}{b_0},\qquad
 K=T_Q\max\{3C_0,20DC_1\},\\
 L_0=\min\left\{\frac{a}{4\sqrt q},\,
                 \frac{b_0}{2\log(2A_0)},\,
                 \frac1{120C_1}\right\}>0,\\
 E=\max\{K,D/L_0\},
 \end{gathered}
\]
where $T_Q\ge1$ is the constant from Lemma~\ref{one-cycle-extension}.
Then $1\le C_0\le K\le E$, and $E$ is independent of $G$.

Fix $G\in\mathcal G$, $N=|V(G)|$, a subset $A\subset V(G)$, and a Lipschitz map $f:A\to Y$.
Put $L=\Lip f$.
If $L>L_0$, fix $y_0\in Y$ and extend $f$ to $F:V(G)\to Y$ by setting $F\equiv y_0$ on $V(G)\setminus A$.
Since $d_G(x,y)\ge1$ for distinct vertices, we have $\Lip F\le D\le(D/L_0)L\le EL$.

It remains to consider $0<L\le L_0$.
By McShane's theorem, extend each coordinate of $f$ to an $L$-Lipschitz function $u_j:V(G)\to\R$.
Then $U=(u_1,\ldots,u_q)$ extends $f$ and satisfies $\Lip U\le\sqrt qL$.
A \emph{median} of $u:V(G)\to\R$ is a number $m_u$ such that at most $N/2$ vertices satisfy $u(x)>m_u$ and at most $N/2$ satisfy $u(x)<m_u$.
Fix a median $m_j$ of each $u_j$ and set $m=(m_1,\ldots,m_q)$.

Given a real-valued $L$-Lipschitz function $u:V(G)\to\R$, a median $m_u$, and $s>0$, set $J=\lceil s/L\rceil-1$.
Then $0\le J<s/L$ and $J\ge s/L-1$.
Define
\[
 \begin{gathered}
 S_0^\pm=\{x\in V(G):\pm(u(x)-m_u)\ge s\},\\
 S_k^\pm=\{x\in V(G):d_G(x,S_0^\pm)\le k\}
 \quad(1\le k\le J).
 \end{gathered}
\]
For $0\le k\le J$ we have
\[
 S_k^\pm\subset\{x\in V(G):\pm(u(x)-m_u)\ge s-kL\}
 \subset\{x\in V(G):\pm(u(x)-m_u)>0\}.
\]
Thus $|S_k^\pm|\le N/2$, and \eqref{random-expansion} gives
\[
 |S_{k+1}^\pm|
 =|S_k^\pm|+|\partial_V S_k^\pm|
 \ge(1+h)|S_k^\pm|\quad(0\le k<J).
\]
The inequality also holds when $S_k^\pm=\varnothing$, so $|S_0^\pm|\le(N/2)(1+h)^{-J}$.
Since $S_0^+\cap S_0^-=\varnothing$, we obtain
\[
 |\{x\in V(G):|u(x)-m_u|\ge s\}|
 \le N(1+h)^{-J}
 \le(1+h)N\exp(-c_hs/L).
\]

Set $W_H=\{x\in V(G):|U(x)-m|>a/2\}$ and $H=G[W_H]$.
Since
\[
 W_H\subset
 \bigcup_{j=1}^q\{x\in V(G):|u_j(x)-m_j|\ge a/(2\sqrt q)\},
\]
the concentration estimate for each coordinate gives
\[
 |W_H|\le q(1+h)N\exp\left(-\frac{c_ha}{2\sqrt qL}\right)
 =A_0Ne^{-b_0/L}.
\]

Let $B=\{x\in V(G):|U(x)-m|<a\}$.
If $\dist(m,Y)\le2a$, then $\dist(U(x),Y)\le|U(x)-m|+\dist(m,Y)<3a$ for $x\in B$, and $U(A)\subset Y$.
Thus $g=P\circ(U|_{A\cup B})$ is a well-defined extension of $f$ with $\Lip g\le M_P\sqrt qL\le C_0L$.
If $\dist(m,Y)>2a$, then $A\cap B=\varnothing$.
Fix $y_0\in Y$ and extend $f$ to $g:A\cup B\to Y$ by setting $g\equiv y_0$ on $B$.
For $x\in A$ and $y\in B$ we have
\[
 \sqrt qL\,d_G(x,y)\ge |U(x)-U(y)|
 \ge\dist(m,Y)-|U(y)-m|>a,
\]
so
\[
 |g(x)-g(y)|\le D
 \le\frac{D\sqrt q}{a}L\,d_G(x,y)\le C_0L\,d_G(x,y).
\]
Since $g|_A$ is $L$-Lipschitz and $g|_B$ is constant, we again have $\Lip g\le C_0L$.

If $W_H=\varnothing$, then $B=V(G)$ and taking $F=g$ gives $\Lip F\le C_0L\le KL$.
If $W_H\ne\varnothing$, then $L\le b_0/(2\log(2A_0))$ implies
\[
 \log\frac N{|W_H|}
 \ge\frac{b_0}{L}-\log A_0
 \ge\frac{b_0}{2L}\ge\log2.
\]
Thus $|W_H|\le N/2$.
For any nonempty subgraph $F_0\subset H$, put $u=|V(F_0)|$.
Since $1\le u\le|W_H|\le N/2$ and $E(F_0)\subset E(G[V(F_0)])$, it follows from \eqref{random-sparsity} that
\[
 \begin{aligned}
 \frac{2|E(F_0)|}{u}
 &\le\frac{2|E(G[V(F_0)])|}{u}
 \le2+\frac{2C_s}{\log(N/u)}\\
 &\le2+\frac{4C_sL}{b_0}=2+C_1L.
 \end{aligned}
\]
Set $\delta=C_1L$ and $t=(60C_1L)^{-1}$.
Since $L\le1/(120C_1)$, we have $t\ge2$ and $\delta t=1/60$.

For each connected component $C$ of $H$, put $A_C=(A\cup B)\cap V(C)$.
Since $d_G\le d_C$ on $V(C)$, the restriction $g|_{A_C}$ is $C_0L$-Lipschitz with respect to $d_C$.
Moreover, every nonempty subgraph of $C$ has average degree at most $2+\delta$.
Thus, by Lemma~\ref{sparse-extension}, the map $g|_{A_C}$ admits an extension $F_C:V(C)\to Y$ satisfying
\[
 \Lip_{d_C}F_C
 \le T_Q\max\{3C_0L,D/(3t)\}
 =T_Q\max\{3C_0,20DC_1\}L=KL.
\]
Since $V(G)\setminus W_H\subset B$ and each $F_C$ agrees with $g$ on $A_C$, these maps together define an extension $F:V(G)\to Y$ of $f$.

Let $\{x,y\}\in E(G)$.
If $x,y\in W_H$, then, since $H$ is an induced subgraph, $x,y$ belong to the same connected component $C$ and $d_C(x,y)=1$.
Hence $|F(x)-F(y)|\le KL$.
If $\{x,y\}\not\subset W_H$, we may assume by symmetry that $x\notin W_H$.
Then
\[
 |U(x)-m|\le a/2,\qquad
 |U(y)-m|\le |U(y)-U(x)|+|U(x)-m|
 \le\sqrt qL+a/2\le3a/4<a.
\]
Thus $x,y\in B$ and $|F(x)-F(y)|=|g(x)-g(y)|\le C_0L\le KL$.
Summing along shortest paths gives $\Lip F\le KL\le EL$.
\end{proof}

\begin{lemma}\label{geometric-realization-extension}
Let $Y$ be a complete $Q$-quasiconvex metric space and let $G$ be a finite connected simple graph with each edge of length $1$.
Then
\[
 e_Y(|G|)\le11Q\,e_Y(V(G)).
\]

\end{lemma}
\begin{proof}
Suppose $e_Y(V(G))<\infty$ and let $E$ be any extension constant for $(V(G),Y)$.
Let $f:A\to Y$ be $L$-Lipschitz on $A\subset |G|$.
By completeness, $f$ extends to $\overline A$ with the same Lipschitz constant.
Put $B=\overline A\cup V(G)$.
Since $V(G)$ is an isometric subspace of $|G|$, Lemma~\ref{relative-addition} gives a further extension $g:B\to Y$ with $\Lip g\le M:=11EL$.

For each edge $e\in E(G)$ the parametrization $q_e:[0,1]\to|G|$ is injective and $1$-Lipschitz (Definition~\ref{def-geometric-realization}).
Put $B_e=q_e^{-1}(B)$ and $g_e=g\circ(q_e|_{B_e})$.
Then $\Lip g_e\le M$.
Since $B_e$ is closed and contains $0,1$, each component of $[0,1]\setminus B_e$ is an open interval $(p,q)$ with endpoints $p,q\in B_e$.
By $Q$-quasiconvexity, extend $g_e$ over each such interval by a path $\gamma:[p,q]\to Y$ joining $g_e(p)$ to $g_e(q)$ with
\[
 \Lip\gamma\le Q\,\frac{d_Y(g_e(p),g_e(q))}{q-p}\le QM.
\]
Since distinct edges meet only at vertices, where the values are prescribed by $g$, these extensions agree on overlaps and define an extension $F:|G|\to Y$ of $f$.

Set $F_e=F\circ q_e$ and take $0\le x<y\le1$.
If $B_e\cap[x,y]=\varnothing$, then $x,y$ lie in the same component $(p,q)$, so $d_Y(F_e(x),F_e(y))\le QM(y-x)$.
If $B_e\cap[x,y]\ne\varnothing$, put $p=\min(B_e\cap[x,y])$ and $q=\max(B_e\cap[x,y])$.
Each nondegenerate end interval $[x,p]$ or $[q,y]$ lies in the closure of a single complementary interval of $B_e$.
Using the path estimates there and the $M$-Lipschitz bound for $g_e$ at $p,q$, we get
\[
 \begin{aligned}
 d_Y(F_e(x),F_e(y))
 &\le QM(p-x)+M(q-p)+QM(y-q)\\
 &\le QM(y-x).
 \end{aligned}
\]
Thus $\Lip F_e\le QM$ on every edge, so $\Lip F\le QM=11QEL$ by the path metric.
Taking the infimum over all such $E$ proves the claim.
\end{proof}

\Needspace{6\baselineskip}

\section{Proofs of the main results}

\begin{lemma}\label{cover-obstruction}
Let $G=(V,E)$ be a finite connected graph of maximum degree at most $\Delta$ with vertex expansion constant $h>0$.
Suppose that $\mathcal U$ is a cover of $V$ of multiplicity at most $m$ and with Lebesgue number $r$.
If $|U|\le |V|/2$ for every $U\in\mathcal U$, then $r\le m\Delta/h$.
\end{lemma}
\begin{proof}
For each $U\in\mathcal U$, put $w_U(x)=\min\{r,d_G(x,V\setminus U)\}$.
Since $r$ is a Lebesgue number, for every $x\in V$ some $U$ contains $B_G(x,r)$ and hence satisfies $w_U(x)=r$.

Fix $U\in\mathcal U$ and let $S_t=\{x\in V:w_U(x)>t\}$ for $t\ge0$.
Since $S_t\subset U$ and $|U|\le |V|/2$, we have $|\partial_E S_t|\ge|\partial_V S_t|\ge h|S_t|$.
Integrating this inequality gives
\[
 h\sum_{x\in V}w_U(x)
 =h\int_0^r |S_t|\,dt
 \le\int_0^r|\partial_E S_t|\,dt
 =\sum_{\{x,y\}\in E}|w_U(x)-w_U(y)|.
\]
Indeed, an edge $\{x,y\}$ with $w_U(x)\le w_U(y)$ belongs to $\partial_E S_t$ precisely when $w_U(x)\le t<w_U(y)$.
Since $w_U$ is $1$-Lipschitz and vanishes outside $U$, the sum is bounded by the number of edges incident to $U$, hence by $\Delta|U|$.
Summing over $U$ and using the multiplicity bound, we obtain
\[
 hr|V|\le h\sum_{U\in\mathcal U}\sum_{x\in V}w_U(x)
 \le\Delta\sum_{U\in\mathcal U}|U|\le m\Delta|V|.
\]
Thus $r\le m\Delta/h$.
\end{proof}

\begin{corollary}\label{no-uniform-covers}
Let $(G_i)$ be an expander sequence.
There is no $m\in\N$ such that for every $r>0$ there exists $D(r)<\infty$ for which each $V(G_i)$ admits a cover of multiplicity at most $m$, mesh at most $D(r)$, and Lebesgue number $r$.
In particular, no finite Nagata dimension bound holds for all $V(G_i)$ with the same linear control constant.
\end{corollary}
\begin{proof}
Fix $\Delta$ and $h$ as in Definition~\ref{def-expanders}.
Suppose such an $m$ exists and fix $r>m\Delta/h$.
Choose $i$ with $N_i=|V(G_i)|>2\Delta^{D(r)+1}$ and let $\mathcal U$ be a cover of $V(G_i)$ as above.
Each nonempty $U\in\mathcal U$ lies in a closed ball of radius $D(r)$ centered at any of its points.
Thus $|U|\le\Delta^{D(r)+1}<N_i/2$ by \eqref{ball-cardinality}, contradicting Lemma~\ref{cover-obstruction}.

A common Nagata dimension bound $n$ with linear control constant $C$ would give such covers with $m=n+1$ and $D(r)=(3C+2)r$ by taking open $r$-neighborhoods of the members of the covers at scale $3r$.
\end{proof}

\begin{lemma}\label{add-point}
Let $Z$ be a proper metric space and $Y$ a complete metric space.
For any $A\subset Z$, $o\in Z$, and $L\ge0$, every $L$-Lipschitz map $f:A\to Y$ admits an extension $F:A\cup\{o\}\to Y$ such that $\Lip F\le2L$.
Moreover, if $Z=\bigvee_{i\in I}(Z_i,o_i)$ is a metric wedge, then
\begin{equation}\label{wedge-extension}
 e_Y(Z)\le2\sup_{i\in I}e_Y(Z_i).
\end{equation}
\end{lemma}
\begin{proof}
Completeness of $Y$ gives an $L$-Lipschitz extension $\bar f:\overline A\to Y$.
If $o\in\overline A$, set $F=\bar f|_{A\cup\{o\}}$.
If $o\notin\overline A$, properness of $Z$ gives a point $a_0\in\overline A$ with $d_Z(o,a_0)=d_Z(o,\overline A)$.
Extend $f$ to $F:A\cup\{o\}\to Y$ by setting $F(o)=\bar f(a_0)$.
Then for any $a\in A$,
\[
 d_Y(F(o),F(a))
 \le Ld_Z(a_0,a)
 \le L\bigl(d_Z(a_0,o)+d_Z(o,a)\bigr)
 \le2L d_Z(o,a).
\]
Hence $\Lip F\le2L$.

For \eqref{wedge-extension}, suppose $S=\sup_i e_Y(Z_i)<\infty$ and take $E>S$.
Given $f$ as above, extend it first to $g:A\cup\{o\}\to Y$ with $\Lip g\le2L$, where $o$ is the common basepoint.
For each $i$, extend $g|_{(A\cap Z_i)\cup\{o\}}$ to $F_i:Z_i\to Y$ with $\Lip F_i\le2EL$.
The maps $F_i$ agree at $o$, the only point shared by distinct summands, and hence define an extension $F:Z\to Y$ of $f$.
If $x\in Z_i$, $y\in Z_j$, and $i\ne j$, the formula for the wedge metric gives
\[
 \begin{aligned}
 d_Y(F(x),F(y))
 &\le d_Y(F_i(x),g(o))+d_Y(g(o),F_j(y))\\
 &\le2EL\bigl(d_Z(x,o)+d_Z(o,y)\bigr)=2EL\,d_Z(x,y).
 \end{aligned}
\]
Thus $\Lip F\le2EL$, and letting $E\downarrow S$ gives \eqref{wedge-extension}.
\end{proof}

\begin{proof}[Proof of Theorems~\ref{corona} and~\ref{main}]
Fix the constants $h,C_s>0$ and the sequence $(G_i)$ from Lemma~\ref{random}, and for each $i\in\N$ choose $o_i\in V(G_i)$.
Consider the ray with vertex set $\N_0$ and edge set $\{\{k,k+1\}:k\in\N_0\}$.
We construct a graph $T$ by identifying, for each $i\in\N$, the vertex $i^2$ of this ray with the vertex $o_i$ of $G_i$.
More precisely, take the vertex set of $T$ to be
\[
 V(T)=\N_0\sqcup\bigsqcup_{i\in\N}
            \bigl(\{i\}\times(V(G_i)\setminus\{o_i\})\bigr)
\]
and define injections $\iota_i:V(G_i)\to V(T)$ by $\iota_i(o_i)=i^2$ and $\iota_i(v)=(i,v)$ $(v\ne o_i)$.
Take the edge set to be
\[
 E(T)=\{\{k,k+1\}:k\in\N_0\}
       \cup\bigcup_{i\in\N}
       \{\{\iota_i(u),\iota_i(v)\}:\{u,v\}\in E(G_i)\}.
\]
Then $T$ is connected and $\deg_T(v)\le42$ for every $v\in V(T)$.
Thus $X=|T|$ is a proper geodesic metric space.
Denote the metric on $|G_i|$ by $d_i$.
Write $\iota_i:|G_i|\to X$ and $\iota_0:[0,\infty)\to X$ for the maps induced by the graph inclusions.
Each $|G_i|$ meets the ray only at $\iota_i(o_i)=i^2$.
If a path joining two points of $|G_i|$ or two points of the ray leaves the respective subspace, we can delete the excursions returning to the same point without increasing its length.
Thus $\iota_i$ and $\iota_0$ are isometric embeddings.
We henceforth identify their domains with their images.

For $i\ne j$, every path from $x\in|G_i|$ to $y\in|G_j|$ passes through $o_i$ and $o_j$ in that order.
Concatenating geodesic segments in $|G_i|$, the ray, and $|G_j|$ therefore gives
\begin{equation}\label{ray-gluing-metric}
 d_X(x,y)=d_i(x,o_i)+|i^2-j^2|+d_j(o_j,y)
 \quad(i\ne j,\ x\in|G_i|,\ y\in|G_j|).
\end{equation}

Fix $Y$ as in Theorem~\ref{main}.
It is complete and, by Lemma~\ref{target-quasiconvex}, $Q$-quasiconvex for some $Q\ge1$.
Proposition~\ref{uniform-vertex-extension} and Lemma~\ref{geometric-realization-extension} give
\[
 \sup_i e_Y(|G_i|)\le 11Q\sup_i e_Y(V(G_i))<\infty.
\]
The ray is a metric tree, so $e_Y([0,\infty))<\infty$ by Lemma~\ref{tree-extension}.
Choose $E_R>e_Y([0,\infty))$ and $E_G>\sup_i e_Y(|G_i|)$.

Let $f:A\to Y$ be $L$-Lipschitz on $A\subset X$.
By Lemma~\ref{relative-addition}, $f$ extends to $g:A\cup[0,\infty)\to Y$ with $\Lip g\le 11E_RL$.
For each $i$, put $A_i=(A\cap|G_i|)\cup\{o_i\}$ and extend $g|_{A_i}$ to $F_i:|G_i|\to Y$ with $\Lip F_i\le 11E_RE_GL$.
Since $F_i(o_i)=g(i^2)$, the maps $F_i$ and $g|_{[0,\infty)}$ agree on their overlaps and define an extension $F:X\to Y$ of $f$.
The map $F$ is $11E_RE_GL$-Lipschitz on each edge and hence on $X$.
The isometric inclusions now give
\[
 \sup_i e_Y(V(G_i))\le\sup_i e_Y(|G_i|)\le e_Y(X)\le 11E_RE_G.
\]

Put $V_i=V(G_i)$, $N_i=|V_i|$, $\Delta=40$, and $W=\bigcup_i V_i\subset X$.
As a subset of $V(T)$, the space $W$ is $1$-discrete, and \eqref{ball-cardinality} gives $|\overline B_W(x,R)|\le42^{R+1}$.
Thus every bounded subset of $W$ is finite and $W$ is proper.
For $i\ne j$, \eqref{ray-gluing-metric} gives
\[
 \dist_W(V_i,V_j)=|i^2-j^2|\ge i+j.
\]
Hence $W$ is an unbounded coarse disjoint union of the $V_i$.

If $\asdim W<\infty$, restricting covers to the $V_i$ would contradict Corollary~\ref{no-uniform-covers}.
Thus $\asdim W=\infty$, and $\asdim W\le\asdim X\le\dim_N X$ gives $\dim_N X=\infty$.

Since $e_{\Sph^1}(W)\le e_{\Sph^1}(X)<\infty$, \eqref{lipschitz-to-corona} gives $\dim\nu W\le1$.
Since $N_i\to\infty$ and the degrees are uniformly bounded, $\diam G_i\to\infty$ by \eqref{ball-cardinality}.
Fix $0<\varepsilon<1$.
Given any $\delta>0$, there exist $i\in\N$ and $x,y\in V_i$ with $d_{G_i}(x,y)\ge2/\delta$.
Define $f:\{x,y\}\to\Sph^0$ by $f(x)=-1$ and $f(y)=1$.
Then $\Lip f=2/d_W(x,y)\le\delta$, so $f$ satisfies the hypothesis of Theorem~\ref{coarse-background}(2) for $n=0$.
Any extension $F:W\to\Sph^0$ changes sign along some edge $\{u,v\}$ of a path from $x$ to $y$ in $G_i$.
Hence $|F(u)-F(v)|=2>2\varepsilon=\varepsilon d_W(u,v)+\varepsilon$.
As $\delta>0$ was arbitrary, Theorem~\ref{coarse-background} rules out $\dim\nu W=0$, proving $\dim\nu W=1$.

For each $i\in\N$ put $R_i=\min\{i,\log N_i/(2\log\Delta)\}$ and define $\mathcal B=\{\overline B_W(x,R_i):i\in\N,\ x\in V_i\}$.
Since $\dist_W(V_i,V_j)\ge i+j$ $(i\ne j)$ and $R_i\le i$, for every $x\in V_i$ we have
\[
 \overline B_W(x,R_i)=\overline B_{G_i}(x,R_i)\subset V_i,\qquad
 |\overline B_W(x,R_i)|\le\Delta^{R_i+1}\le\Delta\sqrt{N_i}.
\]
Since $L_{\mathcal B}(x)\ge R_i$ on $V_i$ and $R_i\to\infty$, the family $\mathcal B$ is coarse.

Suppose $\mathcal B$ admits a coarse refinement $\mathcal V$ of finite multiplicity $m$.
Fix $r>m\Delta/h$.
By Definition~\ref{def-coarse-family}, every ball $B_W(x,r)$ centered outside a bounded set $B$ lies in some member of $\mathcal V$.
Since $B$ is finite and the $V_i$ are pairwise disjoint, we can choose $i$ with $V_i\cap B=\varnothing$ and $N_i>4\Delta^2$.
Then $\mathcal V|_{V_i}$ covers $V_i$ with multiplicity at most $m$ and Lebesgue number $r$.

Every member of $\mathcal V$ meeting $V_i$ lies in a ball of $\mathcal B$ contained in $V_i$, so it has at most $\Delta\sqrt{N_i}<N_i/2$ vertices.
Lemma~\ref{cover-obstruction} now gives $r\le m\Delta/h$, a contradiction.
Hence $\dim_{\rm COARSE}W=\infty$.
\end{proof}

\begin{proof}[Proof of Corollary~\ref{all-corona-dimensions}]
Let $W\subset X$ be as in Theorems~\ref{corona} and~\ref{main}.
Fix $n\ge1$ and $p\in W$, and form $W_n=(W,p)\vee(\Z^n,0)$.
Both summands are $1$-discrete, so $W_n$ is $1$-discrete. Every ball about the common basepoint is finite, so $W_n$ is proper.
The isometric inclusion $W\subset W_n$ gives $\asdim W_n=\infty$.

By Theorem~\ref{main}, $e_{\Sph^n}(W)\le e_{\Sph^n}(X)<\infty$.
Since $e_{\Sph^n}(\Z^n)<\infty$ by Section~\ref{prelim-coarse}, \eqref{wedge-extension} gives $e_{\Sph^n}(W_n)<\infty$, whence $\dim\nu W_n\le n$ by \eqref{lipschitz-to-corona}.
Conversely, $\Z^n$ is a closed isometric subspace of $W_n$, so $\nu\Z^n$ is a closed subspace of $\nu W_n$ by Section~\ref{prelim-coarse}.
Thus $\dim\nu W_n\ge\dim\nu\Z^n=n$.
\end{proof}

\begin{proof}[Proof of Theorem~\ref{compact-main}]
For the graphs in Lemma~\ref{random}, write $V_i=V(G_i)$ and choose $o_i\in V_i$.
Put $N_i=|V_i|$ and $a_i=\diam G_i>0$.
Given $P$ as in the statement, set $d_0=1$ and use $P(s)\to\infty$ to choose $d_i$ inductively so that
\[
 0<d_i<d_{i-1}/2,\qquad
 P(1/d_i)\ge1+\sum_{j=1}^iN_j\quad(i\ge1).
\]
Set $b_i=d_i/a_i$ and form the metric wedge
\[
 K_P=K=\bigvee_{i\in\N}(V_i,b_i d_{G_i},o_i).
\]
Denote the common basepoint by $o$ and the isometric copy of $(V_i,b_i d_{G_i})$ in $K$ by $K_i$.
Then $\diam K_i=d_i$.
Since each $K_i$ is finite and $\diam K_i\to0$, every neighborhood of $o$ has finite complement and every other point is isolated.
Thus $K$ is countably infinite and compact, with $o$ as its unique accumulation point.

For $Y$ as in Theorem~\ref{main}, \eqref{wedge-extension}, scale invariance, and Proposition~\ref{uniform-vertex-extension} give
\[
 e_Y(K)\le 2\sup_i e_Y(K_i)=2\sup_i e_Y(V_i)<\infty.
\]
If $\dim_N K\le n<\infty$ with linear control constant $C$, restricting covers to $K_i$ and rescaling would give the same bounds $n,C$ for all $V_i$, contrary to Corollary~\ref{no-uniform-covers}.
Hence $\dim_N K=\infty$.

Set $r_0=d_1$.
For $0<r\le r_0$, choose $i$ with $d_{i+1}<r\le d_i$.
If $j>i$, then $\diam K_j=d_j\le d_{i+1}<r$, so $\bigcup_{j>i}K_j\subset B_K(o,r)$.
Covering the remaining points by balls of radius $r$ centered at those points, we obtain
\[
 N_K(r)\le 1+\sum_{j=1}^i N_j\le P(1/d_i)\le P(1/r).
\]
\end{proof}

\section*{Acknowledgments}
The author would like to thank OpenAI for providing ChatGPT for Academic Researchers.
The author used the GPT-6, GPT-6.2, and GPT-6.3 models to assist in preparing this manuscript.
The author reviewed and revised the mathematical content and takes full responsibility for
the final manuscript.

\bigskip
\noindent\textsc{Mathematical Institute, Tohoku University}\\
Sendai 980-8578, Japan\\
\textit{Email address:} \texttt{fukano.ryo.t5@dc.tohoku.ac.jp}

\end{document}